\documentclass[11pt,a4paper]{article}
\usepackage[T1]{fontenc}
\usepackage{lmodern,amsmath,amssymb,amsthm,microtype,needspace}
\usepackage[a4paper,top=27mm,bottom=28mm,left=30mm,right=30mm]{geometry}
\usepackage[unicode,hidelinks]{hyperref}
\hypersetup{pdftitle={Stabilizer products and transitive subgroups of the random poset},
  pdfauthor={Guangxin Xue and Jiang Yang},
  pdfsubject={Glass's Problem 12.13 in the Kourovka Notebook},
  pdfkeywords={random poset, small index property, stabilizer products, least supports}}
\newtheorem{theorem}{Theorem}[section]
\newtheorem{proposition}[theorem]{Proposition}
\newtheorem{lemma}[theorem]{Lemma}
\newtheorem{corollary}[theorem]{Corollary}
\theoremstyle{definition}
\newtheorem{definition}[theorem]{Definition}
\theoremstyle{remark}
\newtheorem{remark}[theorem]{Remark}
\newcommand{\Aut}{\operatorname{Aut}}
\newcommand{\pt}[1]{G_{(#1)}}
\newcommand{\st}[1]{G_{\{#1\}}}
\newcommand{\indep}[1]{\mathrel{\perp_{#1}}}
\newcommand{\continuum}{2^{\aleph_0}}
\title{Stabilizer products and transitive subgroups\\ of the random poset}
\author{Guangqi Xue\thanks{Email address: \href{mailto:xueguangqi2003@163.com}{\texttt{xueguangqi2003@163.com}}.}\quad and\quad Jiang Yang\thanks{Corresponding author. Email address: \href{mailto:yangjiangdy@126.com}{\texttt{yangjiangdy@126.com}}.}\\[5pt]
  \small School of Mathematical Sciences, Guangxi Minzu University,\\[-1pt]
  \small Nanning, 530006, Guangxi, China}
\date{}

\begin{document}
\maketitle
\begin{abstract}
Let $G$ be the automorphism group of the countable universal homogeneous poset. For finite subposets $A$ and $B$, we bound the number of factors from their pointwise stabilizers needed to express any element fixing $A\cap B$ pointwise. The upper bound is $2a+1$, where $a$ is the largest number of points in an increasing chain alternating between $A\setminus B$ and $B\setminus A$. For disjoint nonempty $A$ and $B$, some element requires at least $a$ factors. The product formula gives an elementary proof that every proper open subgroup has a finite orbit. Together with the small index theorem in a preprint of Lupini, it gives an affirmative answer to Glass's Problem~12.13 in the \emph{Kourovka Notebook}. We also give the short deduction from the least-support theorem of Boja\'nczyk, Klin and Lasota.
\end{abstract}

\section{Introduction}\label{sec:intro}

Let $P$ be the countable universal homogeneous partially ordered set, also called the random poset, and let $G=\Aut(P)$. This poset occurs in Schmerl's classification of countable homogeneous partial orders \cite{Schmerl}. Glass, McCleary and Rubin proved that $G$ is simple \cite{GMR}. Simplicity rules out proper subgroups of finite index. Indeed, the action of the infinite group $G$ on a finite coset space has a nontrivial kernel, which must then be $G$. At countably infinite index there are already many proper subgroups. For example, the stabilizer of a point has index $\aleph_0$, since its cosets correspond to the points of $P$.

In the twelfth issue of the \emph{Kourovka Notebook} (1992), Glass asked whether a subgroup of index strictly below the continuum can be both proper and transitive on $P$. In the twenty-first edition this is Problem~12.13, on p.~61 \cite{KN}. The answer takes the following form.

\begin{theorem}[Glass's question]\label{thm:glass}
Suppose $H\leq G$, $[G:H]<\continuum$, and $H$ acts transitively on $P$. Then $H=G$.
\end{theorem}

Two results on the automorphism group bear directly on this question. The first concerns the \emph{small index property}, which says here that every abstract subgroup of index below $\continuum$ contains the pointwise stabilizer of a finite set. Barbina and Macpherson recorded the case of the universal homogeneous partial order as open \cite[Introduction]{BM}. Macpherson subsequently singled it out in his survey \cite[Question~5.2.7(ii)]{Mac}. Lupini's 2026 preprint establishes this property for $P$ \cite[Theorem~1.1]{Lupini}. It supplies the passage from the index assumption to a finite set throughout this paper.

The second result concerns least supports. Boja\'nczyk, Klin and Lasota showed that for the action of $G$ on $P$, an element of any nominal $G$-set has a least finite support \cite[Theorem~6]{BKL}. Their journal treatment gives the corresponding generation identity for pointwise stabilizers and includes the partial order among the examples \cite[Theorem~9.3 and Example~10.4]{BKLj}. Applied to the cosets of $H$, this result and Lupini's theorem already imply Theorem~\ref{thm:glass}. The short argument is given in Section~\ref{subsec:application}.

Our direct proof gives a quantitative statement about two pointwise stabilizers. Write $U$ and $V$ for the pointwise stabilizers of finite subposets $A$ and $B$. Then every automorphism fixing $A\cap B$ pointwise is a product of at most $2a+1$ factors from $U\cup V$. Here $a$ counts the points of a longest increasing chain whose membership alternates between $A\setminus B$ and $B\setminus A$. In the disjoint case the same parameter gives a lower bound of $a$ for the worst-case length. The argument uses a sequence of finite copies of $A$ and $B$. A comparison passing from one copy to the next changes membership in the projected chain, which bounds how far it can travel without meeting $A\cap B$.

\section{Preliminaries}\label{sec:prelim}

We write $<$ for the strict order of $P$ and $\leq$ for its reflexive closure. Subsets carry the induced order. An embedding of posets is an injective map that preserves and reflects $<$. Thus it preserves incomparability as well. The characterization of $P$ used here is that every finite poset embeds in $P$ and every isomorphism between finite induced subposets of $P$ extends to an automorphism. Equivalently, $P$ is the Fra\"iss\'e limit of the finite posets \cite[Example~10.4]{BKLj}.

We will use the following consequence over specified points. If $E$ is a finite subposet of $P$ and $F$ is a finite poset containing $E$ as an induced subposet, there is an embedding $F\to P$ fixing every point of $E$. To see this, take any embedding $j\colon F\to P$. The inverse of $j|_E$ extends to an automorphism $s$ by homogeneity. Then $sj$ has the required restriction. In particular, the points of $F\setminus E$ are realized outside $E$.

For a finite $A\subseteq P$ write
\[
  \pt{A}=\{g\in G:g(x)=x\ \text{for every }x\in A\},\qquad
  \st{A}=\{g\in G:gA=A\}.
\]
The first is the pointwise stabilizer and the second is the setwise stabilizer. We have $g\pt{A}g^{-1}=\pt{gA}$ and $\pt{\varnothing}=G$. The topology of pointwise convergence on $G$ has the subgroups $\pt{A}$ as a neighborhood basis of the identity. A subgroup is open exactly when it contains one of them. Every such subgroup has at most countable index, since a coset of $\pt{A}$ is determined by the images of a fixed enumeration of $A$. The small index theorem cited above gives the converse for every index strictly below $\continuum$.

For a left action of $G$ on a set $X$, a finite $A\subseteq P$ \emph{supports} $x\in X$ if every member of $\pt{A}$ fixes $x$. The action is called \emph{nominal} if each element has a finite support. A \emph{least support} is a finite support contained in every other finite support \cite[Definition~4.11]{BKLj}. In the left coset action, $A$ supports the coset $H\in G/H$ exactly when $\pt{A}\leq H$. In this case $gA$ supports $gH$ for every $g\in G$.

\begin{definition}\label{def:ind}
Let $E$ and $F$ be finite subposets of a common poset, with $E\cap F=C$. Write $E\indep{C}F$ if every strict comparison between $E\setminus C$ and $F\setminus C$ factors through $C$. This means that whenever $x<y$ with one endpoint on each side outside $C$, there is a $c\in C$ with $x<c<y$. Thus $E\indep{\varnothing}F$ means that the two sets are disjoint and every point of one is incomparable with every point of the other.
\end{definition}

\Needspace{5\baselineskip}
\begin{lemma}\label{lem:amalgam}
Let $E$ and $F$ be finite posets whose intersection $C$ is an induced subposet of both with the same order. There is a unique order on $E\cup F$ inducing the given orders and satisfying $E\indep{C}F$. If $E\subseteq P$ is specified, the resulting finite poset can be embedded in $P$ over $E$.
\end{lemma}
\begin{proof}
Take the transitive closure of the two strict orders. A directed path with both endpoints in $E$ can be shortened each time it leaves $E$. Its excursion through $F\setminus C$ starts and ends in $C$, and the segment in $F$ gives a strict comparison of its endpoints in $C$. Replace the segment by that comparison in $E$. Thus every nonempty path with endpoints in $E$ gives a strict comparison in $E$. The same argument applies to $F$. This rules out cycles and shows that both given orders are induced. A path joining opposite sides passes through a point of $C$, so the resulting order satisfies Definition~\ref{def:ind}. Conversely, transitivity forces every comparison that factors through $C$, and the definition excludes any other cross-comparison. This proves uniqueness. The embedding follows from the finite extension property above.
\end{proof}

We multiply permutations by $gh(x)=g(h(x))$. For subgroups $U,V\leq G$ and $r\geq 0$, the product $U(VU)^r$ consists of words of the form $u_0v_1u_1\cdots v_ru_r$ with $u_i\in U$ and $v_i\in V$. Identity factors are allowed. The length of an element with respect to $U\cup V$ is the least number of factors needed, with the empty word representing the identity.

\section{Stabilizer products and small index subgroups}\label{sec:main}

\subsection{Alternating copies of two finite posets}\label{subsec:layers}

Fix finite $A,B\subseteq P$ and put $C=A\cap B$ and $Q=A\cup B$. Let $a=a(A,B)$ be the largest number of points in a strictly increasing chain in $Q\setminus C$ whose successive points belong alternately to $A\setminus C$ and $B\setminus C$. Either side may supply the first point. A singleton counts as a chain, and $a=0$ if $Q=C$.

\begin{lemma}\label{lem:layers}
If $a\geq1$, there are finite subposets $X_0,\ldots,X_a$ of $P$ with $X_0=A$ and $X_1=B$. Each even layer is a labelled copy of $A$ over $C$, and each odd layer a labelled copy of $B$ over $C$. Distinct layers meet exactly in $C$. For each $i<a$, the labels give an isomorphism $X_i\cup X_{i+1}\to Q$. The end layers satisfy $X_0\indep{C}X_a$.
\end{lemma}
\begin{proof}
Start with one copy of $C$, shared by all layers, and use fresh points for each copy of $A\setminus C$ or $B\setminus C$. Denote the label map to $Q$ by $\pi$. Put the order of $Q$ on each adjacent pair by means of $\pi$, and take the transitive closure of these strict orders. Each generating step $x\to y$ satisfies $\pi(x)<\pi(y)$. The labels along every nonempty directed path therefore form a strictly increasing chain in $Q$. In particular there are no cycles. If the endpoints lie in a common adjacent pair, the comparison of their labels is already present in that pair. It follows that its induced order is exactly the prescribed one.

Consider a path from one end layer to the other with both endpoints outside $C$. If it avoids $C$, each vertex lies in a unique layer, and every step changes the layer index by at most one. Reaching the opposite end requires at least $a$ changes of layer. At each such change the label switches between $A\setminus C$ and $B\setminus C$. Taking one label from each successive run on the same side gives an increasing chain with at least $a+1$ points of alternating membership. This contradicts the definition of $a$. Hence every comparison between the two ends outside $C$ passes through a point of $C$. Finally embed the finite poset just constructed into $P$ over the prescribed adjacent pair $X_0\cup X_1=Q$. As the embedding reflects order, it preserves the conclusion about the two ends.
\end{proof}

\subsection{A bound on the number of factors}\label{subsec:bound}

\begin{theorem}\label{thm:product}
For any finite $A,B\subseteq P$, let $C=A\cap B$, $U=\pt{A}$ and $V=\pt{B}$. With $a=a(A,B)$ as above,
\begin{equation}\label{eq:product}
             \pt{C}=U(VU)^a .
\end{equation}
In particular, every element of $\pt{C}$ is a product of at most $2a+1$ elements of $U\cup V$.
\end{theorem}
\begin{proof}
Every factor on the right fixes $C$ pointwise. If $a=0$, then $A=B=C$, and the formula reads $\pt{C}=U$. Suppose $a\geq1$ and choose the layers from Lemma~\ref{lem:layers}. Put $T_i=A$ for even $i$ and $T_i=B$ for odd $i$. We first construct a word $w$ that takes $T_a$ onto $X_a$ according to the labels.

For the first adjacent pair take $w_1=1$. Suppose $1\leq i<a$ and $w_i$ maps $T_{i-1}$ and $T_i$ to $X_{i-1}$ and $X_i$, respectively, preserving labels. The map that fixes $X_i$ and sends $X_{i-1}$ to $X_{i+1}$ by labels is an isomorphism of the two adjacent pairs. Extend it to $t_i\in\pt{X_i}$. Then
\[
     s_i=w_i^{-1}t_iw_i\in\pt{T_i},\qquad
     w_{i+1}=t_iw_i=w_i s_i .
\]
Since $T_{i+1}=T_{i-1}$, the new word has the required effect on the next pair. Thus $w=w_a=s_1\cdots s_{a-1}$ takes $T_a$ onto $X_a$. Its factors lie alternately in $V$ and $U$, starting in $V$ when $a>1$. For $a=1$ this is the empty word.

Fix $g\in\pt{C}$. Apply Lemma~\ref{lem:amalgam} to $A\cup gA$ and a fresh copy of $T_a$ over $C$. Its realization gives a set $D$ with $(A\cup gA)\indep{C}D$. Both $X_a$ and $D$ are copies of $T_a$ independent from $A$ over $C$. By uniqueness in Lemma~\ref{lem:amalgam}, the label isomorphism $X_a\to D$ together with the identity on $A$ is a partial isomorphism. Extend it to $b\in U$. In particular, $bw(T_a)=D$.

Similarly, $g|_A$ and the identity on $D$ give an isomorphism $A\cup D\to gA\cup D$, since $g$ fixes $C$ and both orders are determined by the two sides over $C$. Extend this map to $k\in\pt{D}$. Now $r=k^{-1}g\in U$ and $d=(bw)^{-1}k(bw)\in\pt{T_a}$. Hence
\[
                 g=b\,w\,d\,w^{-1}\,(b^{-1}r).
\]
The two outside factors are in $U$. If $a>1$, the two factors next to $d\in\pt{T_a}$ belong to $\pt{T_{a-1}}$. The alternation in $w$ thus gives $2a-1$ alternating factors in $wdw^{-1}$, beginning and ending in $V$. If $a=1$, the middle word consists of $d\in V$ alone. In both cases $g\in U(VU)^a$.
\end{proof}

\begin{proposition}\label{prop:lower}
If $A$ and $B$ are disjoint and nonempty, there is an element of $G$ whose length with respect to $U\cup V$ is at least $a(A,B)$. In particular, the order of growth of the bound in Theorem~\ref{thm:product} is linear in the worst case.
\end{proposition}
\begin{proof}
By Lemma~\ref{lem:amalgam} over the empty set and homogeneity, choose $g\in G$ such that $gQ$ is disjoint from $Q$ and every point of $gQ$ is incomparable with every point of $Q$. Suppose $g=s_1\cdots s_r$ with $r<a$. Since $Q$ is nonempty, $g\ne1$. After combining adjacent factors in the same subgroup, we may take $r\geq1$ and the factors to alternate between $U$ and $V$.

Take a chain of $a$ points witnessing $a(A,B)$. Since $r\leq a-1$, we can use its first $r$ points or start at its second point to obtain consecutive points $p_1<\cdots<p_r$ with $s_i(p_i)=p_i$ for each $i$. Put $w_0=1$ and $w_i=s_1\cdots s_i$. Then $w_{i-1}p_i=w_ip_i$. For $i<r$ we have $w_ip_i<w_ip_{i+1}$. Joining these comparisons yields $p_1\leq g p_r$, with equality for $r=1$. This contradicts the choice of $g$. Finally, a chain of any length $n\geq2$ with its odd positions in $A$ and its even positions in $B$ gives $a=n$. Such chains embed in $P$.
\end{proof}

For instance, take $A=\{x\}$ and $B=\{y\}$ with $x$ and $y$ incomparable. Here $a=1$ and $G=UVU$. Homogeneity extends the interchange of $x$ and $y$ to an automorphism $g$. Every element of $UV$ sends $y$ to a point other than $x$, while every element of $VU$ sends $x$ to a point other than $y$. Hence $g$ has length exactly three.

\Needspace{8\baselineskip}
\subsection{Open subgroups and Glass's question}\label{subsec:application}

\begin{corollary}\label{cor:support}
For every open subgroup $H\leq G$ there is a least finite set $S$ for which $\pt{S}\leq H$. It satisfies
\[
                         \pt{S}\leq H\leq\st{S}.
\]
In particular, every proper open subgroup has a nonempty finite orbit on $P$.
\end{corollary}
\begin{proof}
If $\pt{A}$ and $\pt{B}$ are contained in $H$, formula~\eqref{eq:product} puts $\pt{A\cap B}$ in $H$ as well. Since $H$ is open, choose a finite $S$ of smallest cardinality with $\pt{S}\leq H$. For any finite $F$ with $\pt{F}\leq H$, the intersection $S\cap F$ has the same property. Minimality of $|S|$ gives $S\cap F=S$. Thus $S$ is contained in every such $F$.

For $h\in H$, conjugation gives $\pt{hS}\leq H$. Hence $S\subseteq hS$, and the two finite sets have equal size. This proves $H\leq\st{S}$. If $H$ is proper then $S$ is nonempty, since $\pt{\varnothing}=G$. The orbit under $H$ of any point of $S$ is contained in $S$.
\end{proof}

\begin{proof}[Proof of Theorem~\ref{thm:glass}]
By Lupini's small index theorem \cite[Theorem~1.1, p.~2]{Lupini}, the bound $[G:H]<\continuum$ gives a finite $A\subseteq P$ with $\pt{A}\leq H$. Thus $H$ is open. A transitive subgroup has just one orbit on $P$, and that orbit is infinite. Corollary~\ref{cor:support} therefore gives $H=G$.
\end{proof}

In fact, Lupini's theorem and Corollary~\ref{cor:support} give the \emph{strong small index property} for $G$. Every subgroup of index below $\continuum$ lies between the pointwise and the setwise stabilizers of the same finite set. The argument applies to arbitrary abstract subgroups.

\begin{remark}[The deduction from least supports]\label{rem:least}
There is also a short route to the qualitative conclusion. For an open $H$, the left coset action on $G/H$ is nominal, since a finite support of $H$ transports to a support of every coset. The least-support theorem for the partial order symmetry \cite[Theorem~6]{BKL} gives a least support $S$ of $H\in G/H$. If $h\in H$, then $hH=H$, so $hS$ is another least support of this coset and hence equals $S$. Thus $\pt{S}\leq H\leq\st{S}$. For a transitive $H$ the only possible such $S$ is empty. This recovers the open-subgroup implication without using the product estimate.
\end{remark}

\paragraph*{Declaration of AI assistance.}
OpenAI's ChatGPT (Codex) was used to check parts of the
group-theoretic arguments, to locate and compare references,
and to draft and revise the English text.
The authors retain full responsibility for the mathematical
claims and their presentation.

\end{document}